\RequirePackage{fix-cm}
\documentclass[11pt]{article}
\usepackage[margin=1in]{geometry}
\usepackage{amsmath,amssymb,amsthm,mathtools}
\usepackage{array,booktabs,tabularx,placeins,microtype}
\usepackage{enumitem,graphicx,needspace,xcolor}
\usepackage{tikz}
\usepackage[numbers,sort&compress]{natbib}
\usepackage[hidelinks,hypertexnames=false]{hyperref}
\newcommand{\R}{\mathbb R}
\newcommand{\C}{\mathbb C}
\newcommand{\ip}[2]{\langle #1,#2\rangle}
\newcommand{\norm}[1]{\lVert #1\rVert}
\DeclareMathOperator*{\argmin}{arg\,min}
\DeclareMathOperator{\conv}{conv}
\DeclareMathOperator{\circop}{circ}
\DeclareMathOperator*{\dom}{dom}

\newcommand{\diag}{\operatorname{diag}}

\theoremstyle{plain}
\newtheorem{theorem}{Theorem}[section]
\newtheorem{lemma}[theorem]{Lemma}
\newtheorem{proposition}[theorem]{Proposition}
\newtheorem{corollary}[theorem]{Corollary}
\numberwithin{equation}{section}
\title{Short periodic counterexamples for multiplier-relaxed ADMM}
\author{Min Tao\\[4pt]
\small School of Mathematics, Nanjing University\\
\small Nanjing 210093, China\\
\small \texttt{taom@nju.edu.cn}}
\date{}

\begin{document}
\maketitle

\begin{abstract}
Classical convergence results for the two-block alternating direction method of
multipliers (ADMM) in separable convex programming cover dual relaxation
parameters $\gamma\in(0,(1+\sqrt{5})/2)$. Glowinski asked whether convergence can
be guaranteed for general convex problems throughout the larger interval $(0,2)$.
{We construct two short, directly verifiable periodic counterexamples for
multiplier-relaxed ADMM.} The first uses two finite-valued polyhedral convex
objectives on $\R^{12}$ and yields an orbit of exact period six at $\gamma=39/20$.
The second uses a single pair of finite-valued polyhedral convex functions on
$\R^{24}$, independent of $\gamma$, to produce the same primal orbit of exact
period twelve for every $\gamma\in[19/10,2)$. Only the multiplier cycle and its
initialization depend on $\gamma$. Both problems admit solutions and
Karush--Kuhn--Tucker points. Moreover, in both constructions, every primal
subproblem is strongly convex and coercive and hence has a unique minimizer.
The certificates use max-affine interpolation and positive-definite integer Gram
matrices. The interpolation inequalities are verified by exact rational arithmetic.
These counterexamples show that multiplier-relaxed ADMM can fail to converge for
$\gamma\in[19/10,2)$.
\end{abstract}

\noindent\textbf{Keywords.} Alternating direction method of multipliers, dual step size, periodic orbit,
convex interpolation, counterexample

\noindent\textbf{MSC Classification.} 90C25, 90C30, 65K05

\section{Introduction}\label{sec:introduction}
The alternating direction method of multipliers (ADMM) alternates two primal
minimizations with a multiplier update for linearly constrained convex optimization.
It was introduced in \cite{GabayMercier1976,GlowinskiMarrocco1975}; its connections
with Douglas--Rachford splitting and the proximal point algorithm are developed in
\cite{EcksteinBertsekas1992,LionsMercier1979}; surveys include \cite{BoydEtAl2011,Han2022}.
Applications to semidefinite programming appear in \cite{SZ,Wen}, and perspectives
and tutorials in \cite{Eck12,Glow12,GOY}. Related variants are analyzed in
\cite{Gab83,HMY-SIIMS,TaoYuan,Xu07}.

We study the standard two-block iteration with a fixed penalty and a factor $\gamma$
applied only to the multiplier update, termed \emph{multiplier-relaxed ADMM}.
Classical convergence theory covers $0<\gamma<(1+\sqrt{5})/2$
\cite{FortinGlowinski1983,HeYang1998}. Glowinski \cite[p.~182]{Glowinski1984}
asked whether the full interval $(0,2)$ is admissible for general convex objectives.
This interval is admissible in certain structured settings, including a linear objective
block \cite{GabayMercier1976,Glowinski1984} and convex quadratic programming
\cite{TaoYuan2018}, under their respective assumptions. Suitable strong convexity
can also enlarge the classical range \cite{MaEtAl2021,MR3904088}. The augmented
Lagrangian method permits multiplier relaxation in $(0,2)$ through its proximal-point
interpretation \cite{Gol79,Rock76A}, but ADMM uses one Gauss--Seidel sweep in
place of joint primal minimization.

Constructive searches for cyclic trajectories use convex interpolation and semidefinite
Gram representations \cite{GoujaudDieuleveutTaylor2023}. We specialize this
approach to multiplier-only relaxation in two-block ADMM.

Liu, Dai, and Wen \cite[Theorems~2.1--2.2 and Corollary~2.3]{LiuDaiWen2026}
answered Glowinski's question negatively and obtained closely matching bounds near
$1.88688$ for the universal convergence threshold. Their counterexamples include a
period-$48$ orbit in $\R^{96}$ for a fixed pair of polytope indicator objectives at every
$\gamma\ge 542407991247/287451196000\approx 1.88695681$. The primal cycle is
the same throughout that range. At this factor, they also construct smooth strongly
convex and finite-valued piecewise-quadratic examples. Thus fixed objectives, a
common primal cycle across parameters, and exact Gram certificates
{also occur in their construction.}

The present paper gives shorter, lower-dimensional explicit polyhedral certificates.
{We obtained these counterexamples independently of Liu, Dai, and Wen
\cite{LiuDaiWen2026}. Cyclic symmetry reduces the pairwise interpolation checks to
five nonzero displacements for the six-cycle and eleven for the twelve-cycle.}
\begin{enumerate}
\item Two finite-valued polyhedral convex objectives on $\R^{12}$ generate an exact
six-cycle at $\gamma=39/20$.
\item One fixed pair of finite-valued polyhedral convex objectives on $\R^{24}$ generates
the same primal twelve-cycle for every $\gamma\in[19/10,2)$. Only the multiplier
cycle and its initialization depend on $\gamma$.
\item Both problems have KKT points and unique primal updates. Integer Gram matrices
and exact rational interpolation inequalities certify the cycles without numerical tolerances.
\end{enumerate}
Neither the periods nor the dimensions are claimed to be minimal.

Section~2 states the iteration and main results. Section~3 gives the realization
principle, and Sections~4--5 present the two certificates. Section~6 discusses penalty
scaling and the relation to known threshold bounds. Appendices~A--D give the full
positive-definiteness proofs and exact interpolation calculations. Appendix~E describes
the semidefinite search, and Appendix~F illustrates the six-cycle.

\section{Multiplier-relaxed ADMM and the main results}\label{sec:method}

\subsection{ADMM}
Consider the separable convex optimization problem
\begin{equation}\label{eq:2.1}
 \min_{x\in\mathcal X,\,y\in\mathcal Y}
 \{\theta_1(x)+\theta_2(y):Ax+By=b\},
\end{equation}
where $A\in\R^{m\times n_1}$, $B\in\R^{m\times n_2}$, $b\in\R^m$,
$\mathcal X\subseteq\R^{n_1}$ and $\mathcal Y\subseteq\R^{n_2}$ are nonempty
closed convex sets, and $\theta_1:\R^{n_1}\to\R$ and
$\theta_2:\R^{n_2}\to\R$ are convex. Given $\beta>0$, define
\begin{equation}\label{eq:2.2}
 \mathcal L_\beta(x,y,z)=\theta_1(x)+\theta_2(y)
 -\langle z,Ax+By-b\rangle+\frac\beta2\|Ax+By-b\|^2.
\end{equation}
The multiplier-relaxed ADMM iteration for \eqref{eq:2.1} is
\begin{subequations}\label{eq:2.3}
\begin{align}
 x^{k+1}&\in\argmin_{x\in\mathcal X}\mathcal L_\beta(x,y^k,z^k),\label{eq:2.3a}\\
 y^{k+1}&\in\argmin_{y\in\mathcal Y}\mathcal L_\beta(x^{k+1},y,z^k),\label{eq:2.3b}\\
 z^{k+1}&=z^k-\gamma\beta(Ax^{k+1}+By^{k+1}-b),\label{eq:2.3c}
\end{align}
\end{subequations}
where $\gamma>0$ and the primal minima are assumed to be attained.
The choice $\gamma=1$ recovers classical ADMM. Fortin and Glowinski
\cite{FortinGlowinski1983} established the classical enlarged range below the
golden ratio. Here $\gamma$ appears only in \eqref{eq:2.3c}; it is distinct from
the primal relaxation used in generalized ADMM
\cite{EcksteinBertsekas1992}.

\subsection[Glowinski's question]{\texorpdfstring{{Glowinski's question}}{Glowinski's question}}
In Glowinski's monograph \cite[p.~182]{Glowinski1984}, ALG2 is \eqref{eq:2.3},
with $r=\beta$ and $\rho=\gamma\beta$. He asks whether convergence extends
to $0<\rho<2r$ in \eqref{eq:2.3}, or equivalently $0<\gamma<2$, for general
convex objectives. The results of \cite{LiuDaiWen2026} and the constructions
below give negative answers.

\subsection{The counterexample setting}
We specialize \eqref{eq:2.1} to
\begin{equation}\label{eq:2.4}
 \min_{x,y\in\R^d}\{\theta_1(x)+\theta_2(y):x+y=0\},
\end{equation}
by taking $A=B=I$, $b=0$, and $\mathcal X=\mathcal Y=\R^d$.
Throughout the construction, \eqref{eq:2.3} is used with $\beta=1$.
Consequently, the augmented Lagrangian is
\begin{eqnarray*}
   L(x,y,z)=\theta_1(x)+\theta_2(y)-\ip{z}{x+y}
            +\frac12\norm{x+y}^2.
\end{eqnarray*}
For a relaxation factor $\gamma>0$, \eqref{eq:2.3} specializes to
\begin{subequations}\label{eq:2.5}
\begin{align}
 x^{k+1}
 &=\argmin_{x\in\R^d}
   \left\{\theta_1(x)-\ip{z^k}{x+y^k}
          +\frac12\norm{x+y^k}^2\right\}, \label{eq:2.5a}\\
 y^{k+1}
 &=\argmin_{y\in\R^d}
   \left\{\theta_2(y)-\ip{z^k}{x^{k+1}+y}
          +\frac12\norm{x^{k+1}+y}^2\right\}, \label{eq:2.5b}\\
 z^{k+1}
 &=z^k-\gamma(x^{k+1}+y^{k+1}).\label{eq:2.5c}
\end{align}
\end{subequations}
Recall that a Karush--Kuhn--Tucker (KKT) point $(x^*,y^*,z^*)$
of (\ref{eq:2.4}) satisfies
\begin{equation}\label{eq:2.6}
 z^*\in\partial\theta_1(x^*),\qquad
 z^*\in\partial\theta_2(y^*),\qquad x^*+y^*=0.
\end{equation}

\subsection{Main results}
In this subsection, we provide the main results of this paper.

\begin{theorem}\label{thm:main}
There exist continuous polyhedral convex functions
$\theta_1,\theta_2:\R^{12}\to\R$ satisfying the following:
\begin{enumerate}[label=\textup{(\roman*)}]
\item Problem~\eqref{eq:2.4} has a global solution $(0,0)$, and $(0,0,0)$ is a
      KKT point.
\item Neither $\theta_1$ nor $\theta_2$ is affine or quadratic.
\item With $\gamma=39/20$, $\beta=1$, and the initialization specified in Section~4.2,
iteration
   \eqref{eq:2.3} generates an orbit of exact period six. Consequently, the
   iterates do not converge.
\item Both primal subproblems in \eqref{eq:2.3a} and \eqref{eq:2.3b} have
      unique minimizers.
\end{enumerate}
Consequently, the interval $0<\gamma<2$ is not a universal convergence range
for multiplier-relaxed ADMM.
\end{theorem}
The next theorem gives one fixed problem with a nonconvergent orbit for every $\gamma\in[19/10,2)$.

\begin{theorem}\label{twelve:thm:main}
There exist polyhedral convex functions
$f,g:\R^{24}\to\R$ satisfying the following:
\begin{enumerate}[label=\textup{(\roman*)}]
\item $f(x)\ge 0$ and $g(y)\ge 0$ for all $x\in\dom f$ and $y\in\dom g$,
and $(x,y)=(0,0)$ is a global solution of
\eqref{eq:2.4} with $\theta_1=f$ and $\theta_2=g$.
\item {For $\beta=1$ and every $\gamma\in[19/10,2)$, iteration
\eqref{eq:2.3} with initialization \eqref{eq:5.11} generates the same primal cycle.
Both the primal and multiplier cycles have exact period twelve.}
\item Every primal subproblem has a unique minimizer.
\end{enumerate}
For every fixed $\beta>0$, a suitably scaled objective pair gives
the same primal cycle and remains independent of $\gamma$.
\end{theorem}

\subsection{Proof route}
Lemma~3.1 realizes finitely many prescribed subgradients by max-affine objectives.
Proposition~3.2 then reduces the ADMM cycle to strict interpolation inequalities.
The integer Gram matrices in Sections~4 and~5 satisfy these inequalities.
For the interval construction, two slopes at each cycle point provide the required
subgradients by convex combination, while both objectives remain fixed.

\section{Convex interpolation}\label{sec:interpolation}

We first establish a finite convex interpolation lemma that constructs a max-affine
convex function with prescribed subgradients at finitely many given points. Applying
this construction to each objective then realizes a prescribed cycle as a trajectory of
\eqref{eq:2.5} for the given $\gamma$. Throughout this section, $N$ is a positive integer and
$[N]:=\{1,\ldots,N\}$.

\subsection{Max-affine interpolation}

\begin{lemma}\label{lem:interpolation}
Let \(u_1,\ldots,u_N\in\R^d\), and let each \(V_i\subset\R^d\) be a
nonempty finite set of slope vectors. Assume that for each $i\in[N]$ and $v\in V_i$,
\begin{align}
    \ip{v}{u_i-u_j}&>0 &&(j\ne i),\label{eq:3.1}\\
    \ip{v}{u_i}&>0 &&(i\in[N]).\label{eq:3.2}
\end{align}

Define
\[
    \phi(u)=\max\Bigl\{0,\ \ip{v}{u-u_i}:
      i\in[N],\ v\in V_i\Bigr\}.
\]
Then \(\phi\) is finite-valued, continuous, polyhedral, and convex, and
\begin{equation}\label{eq:3.3}
    \partial\phi(u_i)=\conv\bigl(\{0\}\cup V_i\bigr),
    \qquad i\in[N].
\end{equation}
Moreover, \(\phi\) vanishes on a neighborhood of the origin but is not
identically zero.  In particular, \(\phi(0)=0\) and
\(0\in\partial\phi(0)\).
\end{lemma}

\begin{proof}
At \(u_i\), every piece indexed by \(i\), as well as
the constant zero piece, has value zero. If \(j\ne i\) and \(v\in V_j\), then
\(\ip{v}{u_i-u_j}=-\ip{v}{u_j-u_i}<0\) by \eqref{eq:3.1}.
Thus exactly the pieces with slopes in \(\{0\}\cup V_i\) are active at
\(u_i\), and the subdifferential formula \eqref{eq:3.3} follows.
By \eqref{eq:3.2}, every nonconstant affine piece is strictly
negative at the origin. Since there are finitely many pieces,
there exists a neighborhood of the origin on which \(\phi\equiv0\).
Finally, for any \(v\in V_i\),
\(\phi(2u_i)\ge\ip{v}{u_i}>0\), so \(\phi\) is not identically zero.
\end{proof}

\subsection{Realizing a cycle}
We now derive a criterion for a cyclic sequence to be generated by
multiplier-relaxed ADMM \eqref{eq:2.5}. All cycle subscripts are interpreted modulo
$N$, so that $y_0=y_N$ and $z_{N+1}=z_1$.

\begin{proposition}[Realization of a prescribed cycle]\label{prop:cycle}
Let $\gamma>0$ and let $y_i,z_i\in\R^d$ for $i\in[N]$. Define
\begin{subequations}\label{eq:3.4}
\begin{align}
 x_i&=\frac1\gamma(z_i-z_{i+1})-y_i,\label{eq:3.4a}\\
 q_i&=z_i-x_i-y_i,\label{eq:3.4b}\\
 p_i&=z_i-x_i-y_{i-1}=q_i+y_i-y_{i-1},\label{eq:3.4c}
\end{align}
\end{subequations}
for $i\in[N]$. Assume that
\begin{equation}\label{eq:3.5}
\begin{aligned}
 \ip{p_i}{x_i-x_j}&>0 &&(i\ne j),\\
 \ip{q_i}{y_i-y_j}&>0 &&(i\ne j),\\
 \ip{p_i}{x_i}&>0,\qquad \ip{q_i}{y_i}>0
 &&i\in[N].
\end{aligned}
\end{equation}
Let
\begin{equation}\label{eq:3.6}
\begin{aligned}
 \theta_1(x)&=\max\{0,\ \ip{p_i}{x-x_i}:i\in [N]\},\\
 \theta_2(y)&=\max\{0,\ \ip{q_i}{y-y_i}:i\in [N]\}.
\end{aligned}
\end{equation}
If iteration~\eqref{eq:2.3}, with $\beta=1$, is initialized at $y^0=y_N$ and $z^0=z_1$, then
\begin{equation}\label{eq:3.7}
 (y^k,z^k)=(y_{i-1},z_i)
 \quad\Longrightarrow\quad
 (x^{k+1},y^{k+1},z^{k+1})=(x_i,y_i,z_{i+1}).
\end{equation}
Consequently, the sequence $(y^k,z^k)$ is $N$-periodic.
\end{proposition}

\begin{proof}
Applying Lemma~\ref{lem:interpolation} with slope sets
$V_i=\{p_i\}$ at $x_i$ and $V_i=\{q_i\}$ at $y_i$ gives
\begin{equation}\label{eq:3.8}
 p_i\in\partial\theta_1(x_i),\qquad
 q_i\in\partial\theta_2(y_i),\qquad i\in[N].
\end{equation}
Suppose that $(y^k,z^k)=(y_{i-1},z_i)$.
By \eqref{eq:3.4c}, \eqref{eq:3.4b}, and
\eqref{eq:3.8},
\[
 0\in\partial\theta_1(x_i)-z_i+x_i+y_{i-1},
 \qquad
 0\in\partial\theta_2(y_i)-z_i+x_i+y_i.
\]
These are the optimality conditions for \eqref{eq:2.3a} and \eqref{eq:2.3b},
respectively. Both subproblem objectives are $1$-strongly
convex. Uniqueness therefore gives
$x^{k+1}=x_i$ and $y^{k+1}=y_i$. By \eqref{eq:3.4a},
$
 z^{k+1}=z_i-\gamma(x_i+y_i)=z_{i+1}.
$
This proves \eqref{eq:3.7}; iteration from
$(y^0,z^0)=(y_N,z_1)$ establishes the asserted periodicity.
\end{proof}

\subsection{Discovery}
A semidefinite search imposes the interpolation conditions as linear inequalities in a
block-circulant Gram matrix. Strict feasibility permits rational approximation and
integer scaling. The search formulation is given in Appendix~E while the proofs below
use only the exact certificates.

\section{Exact six-cycle certificate}\label{sec:certificate}

The preceding section reduces the construction to \eqref{eq:3.5}.
We now satisfy these conditions for $N=6$ and $\gamma=39/20$ by constructing a Gram matrix.
The matrix determines all required inner products, so verification can be carried out using exact arithmetic.

\subsection{The integer Gram matrix}

For a vector $(c_0,\ldots,c_5)$, let
$\operatorname{circ}(c_0,\ldots,c_5)$ denote the $6\times6$ circulant matrix
whose first row is $(c_0,\ldots,c_5)$ and whose subsequent rows are cyclic right
shifts. Define
\begin{equation}\label{eq:4.1}
 M=\begin{pmatrix}A&B\\B^\top&C\end{pmatrix}\in\R^{12\times12},
\end{equation}
where
\begin{equation}\label{eq:4.2}
\begin{aligned}
 A&=\operatorname{circ}(50,-28,12,-17,12,-28),\\
 B&=\operatorname{circ}(224,-129,152,-63,-34,-151),\\
 C&=\operatorname{circ}(1617,-556,7,-517,7,-556).
\end{aligned}
\end{equation}

\begin{lemma}\label{lem:Mpd}
The matrix $M$ in \eqref{eq:4.1}--\eqref{eq:4.2} is positive definite.
\end{lemma}

The proof is in Appendix~A.

\subsection{Cycle vectors and interpolation inequalities}\label{sect4.2}

Let $R=M^{1/2}$ be the symmetric positive-definite square root of $M$, and let
$e_1,\ldots,e_{12}$ be the standard basis of $\R^{12}$. Define
\begin{equation}\label{eq:4.3}
 y_i=Re_i,\qquad z_i=Re_{6+i},\qquad i=1,\ldots,6.
\end{equation}
Basis-vector indices wrap separately within the two blocks of six; for
example, $e_0$ denotes $e_6$ and $e_{6+6+1}$ denotes $e_7$.
Setting $\gamma=39/20$ in \eqref{eq:3.4} gives
\begin{equation}\label{eq:4.4}
\begin{aligned}
 x_i&=\frac{20}{39}(z_i-z_{i+1})-y_i,\\
 q_i&=z_i-x_i-y_i,\\
 p_i&=q_i+y_i-y_{i-1}.
\end{aligned}
\end{equation}
Write
\[
  x_i=R\xi_i,\qquad q_i=R\kappa_i,\qquad p_i=R\pi_i.
\]
Applying $R^{-1}$ to \eqref{eq:4.4} gives
\begin{equation}\label{eq:4.5}
\begin{aligned}
 \xi_i&=\frac{20}{39}(e_{6+i}-e_{6+i+1})-e_i,\\
 \kappa_i&=e_{6+i}-\xi_i-e_i
          =\frac{19}{39}e_{6+i}+\frac{20}{39}e_{6+i+1},\\
 \pi_i&=\kappa_i+e_i-e_{i-1}.
\end{aligned}
\end{equation}

All required inner products are rational bilinear forms in $M$, because
$\ip{Ra}{Rb}=a^\top M b$. Thus no numerical square root is needed to verify the interpolation conditions.

Let \(S\) denote the cyclic right-shift matrix on \(\R^6\), and set
\[
 P=\diag(S,S).
\]
The matrix \(P\) shifts each block of six coordinates separately. We have \(P^\top P=I\), and  \(P^6=I\). With our blockwise
indexing convention,
\[
 Pe_i=e_{i+1},\qquad Pe_{6+i}=e_{6+i+1}.
\]
Applying these identities to \eqref{eq:4.5} gives
\begin{equation}\label{eq:4.6}
 \xi_i=P^{i-1}\xi_1,\qquad
 \kappa_i=P^{i-1}\kappa_1,\qquad
 \pi_i=P^{i-1}\pi_1.
\end{equation}
The block-circulant structure gives $P^\top MP=M$. By uniqueness of the positive
definite square root, $P^\top RP=R$, and hence
\begin{equation}\label{eq:4.7}
 RP=PR.
\end{equation}
It follows from \eqref{eq:4.6} and \eqref{eq:4.7} that the actual Euclidean
vectors satisfy
\begin{equation}\label{eq:4.8}
 y_i=P^{i-1}y_1,\; z_i=P^{i-1}z_1,\;
 x_i=P^{i-1}x_1,\; q_i=P^{i-1}q_1,\; p_i=P^{i-1}p_1.
\end{equation}
Thus all five prescribed vector sequences are six-periodic.

\begin{proposition}\label{prop:exact}
The vectors in \eqref{eq:4.3}--\eqref{eq:4.4} satisfy all conditions in
\eqref{eq:3.5} with $N=6$.
\end{proposition}
The proof is in Appendix~B. The state-transition diagram and exact normalized
multiplier correlations are given in Appendix~F.

We conclude this section by proving Theorem~\ref{thm:main}.

\begin{proof}[Proof of Theorem~\ref{thm:main}]
Take the six-cycle vectors from Section~\ref{sec:certificate}.
For $N=6$, define the objectives by \eqref{eq:3.6}.
Lemma~\ref{lem:interpolation} and
Proposition~\ref{prop:exact} show that the resulting functions are
finite-valued, continuous, polyhedral, and convex, with
$p_i\in\partial\theta_1(x_i)$ and $q_i\in\partial\theta_2(y_i)$ for all $i$.
Initialize the method by
\[
 x^0=x_6,\qquad y^0=y_6,\qquad z^0=z_1.
\]
Proposition~\ref{prop:cycle} successively gives
\[
(x_6,y_6,z_1)\longmapsto(x_1,y_1,z_2)\longmapsto\cdots
 \longmapsto(x_6,y_6,z_1).
\]
Hence $(x^6,y^6,z^6)=(x^0,y^0,z^0)$. The period is exactly six:
positive definiteness of $M$ makes $R$ invertible, so
$z_i=Re_{6+i}$ are pairwise distinct. Therefore $z^k$ cannot return to $z^0$
at any time $1\le k\le5$.

Lemma~\ref{lem:interpolation} also gives
$
 \theta_1(0)=\theta_2(0)=0,\;
 0\in\partial\theta_1(0),\; 0\in\partial\theta_2(0).$
Thus $(0,0)$ solves \eqref{eq:2.4}, and $(0,0,0)$ is a KKT point that satisfies
\eqref{eq:2.6}. Each objective vanishes on a neighborhood of the origin but is
not identically zero; hence neither $\theta_1$ nor $\theta_2$ is
 affine or quadratic.
Since $\theta_1,\theta_2\ge0$, the quadratic terms make the two
subproblem objectives in \eqref{eq:2.5a} and \eqref{eq:2.5b}
$1$-strongly convex and coercive. Thus both subproblems attain unique minima.
\end{proof}

\section{A twelve-cycle for \texorpdfstring{$\gamma$}{gamma} in an interval}
\label{sec:interval}

We now prove Theorem~\ref{twelve:thm:main}. The symbols
$M,R,x_i,y_i,z_i,p_i,q_i$ in this section refer to the interval
construction; they differ from the vectors and Gram matrix of the
preceding six-cycle construction.
Here $f,g$ are the two objective functions in
\eqref{eq:2.4}, with the same ADMM iteration \eqref{eq:2.3}.
The max-affine mechanism of Section~3 is used with two
endpoint slopes at each cycle point, so that the objectives remain
unchanged as $\gamma$ varies.

\subsection{The explicit Gram matrix and cycle vectors}

For a row vector $v=(v_0,\ldots,v_{11})$, let $\circop(v)$ be the
$12\times12$ circulant matrix with entries
\[
 [\circop(v)]_{ij}=v_{(j-i)\bmod12},\qquad 1\le i,j\le12.
\]
Thus subsequent rows are cyclic right shifts of the first row. Define
\begin{equation}\label{eq:5.1}
\begin{aligned}
 a={}&(178,-97,119,-63,6,-28,-51,-28,6,-63,119,-97),\\
 b={}&(864,-342,705,-202,181,-202,-185,-340,-23,-477,501,-480),\\
 c={}&(4822,-1352,3331,-1860,370,-2349,\\
     &\hspace{1.15em}-1101,-2349,370,-1860,3331,-1352),
\end{aligned}
\end{equation}
and set
\[
 A=\circop(a),\qquad B=\circop(b),\qquad C=\circop(c),\qquad
 M=\begin{pmatrix}A&B\\B^\top&C\end{pmatrix}.
\]

\begin{lemma}\label{twelve:lem:pd}
The integer matrix $M\in\R^{24\times24}$ is positive definite.
\end{lemma}

The exact Fourier-block calculation is given in
Appendix~C. It proves positive definiteness
without relying on floating-point eigenvalues.

Let $R=M^{1/2}$ be the symmetric positive-definite square root, and let
$e_1,\ldots,e_{24}$ be the standard basis. For $i=1,\ldots,12$, define
\begin{equation}\label{eq:5.2}
 y_i=Re_i,\qquad z_i=Re_{12+i}.
\end{equation}
All cycle indices below are interpreted modulo twelve. At the base
parameter $\gamma_0=19/10$, set
\begin{equation}\label{eq:5.3}
 \begin{aligned}
 x_i&=\frac{10}{19}(z_i-z_{i+1})-y_i,\\
 q_i&=z_i-x_i-y_i,\\
 p_i&=z_i-x_i-y_{i-1}=q_i+y_i-y_{i-1}.
 \end{aligned}
\end{equation}
Thus,
\begin{equation}\label{eq:5.4}
 x_i+y_i=\frac{10}{19}(z_i-z_{i+1}).
\end{equation}

For explicit computations, write $x_i=R\xi_i$, $q_i=R\kappa_i$, and $p_i=R\pi_i$, and set
 $v_i=e_i$ and $w_i=e_{12+i}$
with indices taken modulo twelve. Then
\begin{equation}\label{eq:5.5}
 \begin{aligned}
 \xi_i&=\frac{10}{19}(w_i-w_{i+1})-v_i,\\
 \kappa_i&=\frac9{19}w_i+\frac{10}{19}w_{i+1},\\
 \pi_i&=\kappa_i+v_i-v_{i-1}.
 \end{aligned}
\end{equation}
\subsection{Exact interpolation inequalities}

\begin{proposition}\label{twelve:prop:certificate}
For every $i\ne j$, the vectors in \eqref{eq:5.2}--\eqref{eq:5.3} satisfy
\begin{equation}\label{eq:5.6}
 \ip{p_i}{x_i-x_j}>0,\quad
 \ip{z_i}{x_i-x_j}>0,\quad
 \ip{q_i}{y_i-y_j}>0,\quad
 \ip{z_i}{y_i-y_j}>0.
\end{equation}
In addition, for every $i$,
\begin{equation}\label{eq:5.7}
 \ip{p_i}{x_i}>0,\quad \ip{z_i}{x_i}>0,\quad
 \ip{q_i}{y_i}>0,\quad \ip{z_i}{y_i}>0.
\end{equation}
\end{proposition}
The proof is in  Appendix~D.

\subsection{Constructing the pair of objectives for \texorpdfstring{$\gamma\in[19/10,2)$}{gamma in [19/10, 2)}}

Define two slopes for each objective at every cycle point:
\[
 p_i^-:=p_i,\qquad p_i^+:=p_i+\frac1{19}z_i,
 \qquad
 q_i^-:=q_i,\qquad q_i^+:=q_i+\frac1{19}z_i.
\]
Now define the fixed functions
\begin{equation}\label{eq:5.8}
\begin{aligned}
 f(x)&:=\max\left\{0,\ \ip{p_i^-}{x-x_i},\
                         \ip{p_i^+}{x-x_i}:1\le i\le12\right\},
 \\
 g(y)&:=\max\left\{0,\ \ip{q_i^-}{y-y_i},\
                         \ip{q_i^+}{y-y_i}:1\le i\le12\right\}.
\end{aligned}
\end{equation}
Each maximum contains twenty-five affine pieces.

\begin{lemma}\label{twelve:lem:interpolation}
Let the functions $f$ and $g$ be defined by \eqref{eq:5.8}. Then they
are finite-valued, continuous, polyhedral, and convex. At each cycle point,
\begin{equation}\label{eq:5.9}
 \partial f(x_i)=\conv\{0,p_i^-,p_i^+\},\qquad
 \partial g(y_i)=\conv\{0,q_i^-,q_i^+\}.
\end{equation}
Both functions vanish on a neighborhood of the origin and are not
identically zero.
\end{lemma}

\begin{proof}
Proposition~\ref{twelve:prop:certificate} verifies
(3.1) and (3.2) for the slope sets
\(V_i=\{p_i^-,p_i^+\}\) at \(x_i\) and
\(V_i=\{q_i^-,q_i^+\}\) at \(y_i\). Applying
Lemma~3.1 twice gives the structural properties,
the two subdifferential formulas in \eqref{eq:5.9}, and the
claims at the origin.
\end{proof}

For an arbitrary fixed $\gamma\in[19/10,2)$, set
\[
 \tau:=10\gamma-19\in[0,1),\qquad
 z_i^{(\gamma)}:=\frac{10\gamma}{19}z_i
                  =\left(1+\frac\tau{19}\right)z_i.
\]
The subgradients needed at this parameter are
\begin{equation}\label{eq:5.10}
 \begin{aligned}
 p_i^{(\gamma)}
 &:=(1-\tau)p_i^-+\tau p_i^+
   =p_i+\frac\tau{19}z_i\in\partial f(x_i),\\
 q_i^{(\gamma)}
 &:=(1-\tau)q_i^-+\tau q_i^+
   =q_i+\frac\tau{19}z_i\in\partial g(y_i).
 \end{aligned}
\end{equation}
The inclusions follow directly from \eqref{eq:5.9}.

\subsection{Verification of the exact ADMM orbit}

\begin{proof}[Proof of Theorem~\ref{twelve:thm:main}]
Use the functions in \eqref{eq:5.8}. Fix any
$\gamma\in[19/10,2)$, and initialize \eqref{eq:2.5} by
\begin{equation}\label{eq:5.11}
 x^0=x_{12},\qquad y^0=y_{12},\qquad
 z^0=z_1^{(\gamma)}=\frac{10\gamma}{19}z_1.
\end{equation}

Suppose that the current state satisfies
$y^k=y_{i-1}$ and $z^k=z_i^{(\gamma)}$. The definitions give
\begin{equation}\label{eq:5.12}
 p_i^{(\gamma)}=z_i^{(\gamma)}-x_i-y_{i-1},\qquad
 q_i^{(\gamma)}=z_i^{(\gamma)}-x_i-y_i.
\end{equation}
Together with \eqref{eq:5.10}, these identities give the two primal optimality conditions:
\[
 0\in\partial f(x_i)+x_i+y_{i-1}-z_i^{(\gamma)},\qquad
 0\in\partial g(y_i)+x_i+y_i-z_i^{(\gamma)}.
\]
Strong convexity therefore yields $x^{k+1}=x_i$ and $y^{k+1}=y_i$.

Finally, \eqref{eq:5.4} gives
\[
 z^{k+1}
 =z_i^{(\gamma)}-\gamma(x_i+y_i)
 =\frac{10\gamma}{19}z_i
   -\frac{10\gamma}{19}(z_i-z_{i+1})
 =z_{i+1}^{(\gamma)}.
\]
Thus every transition is verified:
\begin{equation}\label{eq:5.13}
 (y_{i-1},z_i^{(\gamma)})
 \longmapsto(x_i,y_i,z_{i+1}^{(\gamma)}).
\end{equation}
Starting from \eqref{eq:5.11}, the full sequence follows
\[
 (x_{12},y_{12},z_1^{(\gamma)})
 \longmapsto(x_1,y_1,z_2^{(\gamma)})
 \longmapsto\cdots\longmapsto
 (x_{12},y_{12},z_1^{(\gamma)}).
\]
Since $M\succ0$, the matrix $R$ is invertible. Thus $y_i=Re_i$ and
$z_i^{(\gamma)}=(10\gamma/19)Re_{12+i}$ are pairwise distinct. The first block
of $\xi_i$ is $-e_i$, so the $x_i=R\xi_i$ are also pairwise distinct.
Consequently, the primal and full orbits have exact period twelve and do not converge.

Both $f$ and $g$ are nonnegative, and
Lemma~\ref{twelve:lem:interpolation} gives
\[
 f(0)=g(0)=0,\qquad 0\in\partial f(0),\qquad0\in\partial g(0).
\]
Hence $(0,0)$ solves \eqref{eq:2.4} and $(0,0,0)$ is a KKT point.
Both functions vanish near the origin but are not identically zero, so neither is
affine or quadratic.
Since $f,g\ge0$, the quadratic terms make both primal subproblem
objectives $1$-strongly convex and coercive, so each has a unique minimizer.
\end{proof}

For every $\gamma\in[19/10,2)$, this construction yields a nonconvergent orbit of
iteration \eqref{eq:2.5}. All numbers in \eqref{eq:5.1}, (D2), and Table~2 are exact.

\section{Penalty scaling and comparison with threshold bounds}\label{sec:consequences}
We now return to the penalty convention in \eqref{eq:2.2} and \eqref{eq:2.3c}.

\begin{corollary}\label{cor:beta}
For every fixed penalty $\beta>0$, suitable scaling preserves the
six-cycle at $\gamma=39/20$ and the fixed-objective twelve-cycle for every
$\gamma\in[19/10,2)$. For the latter construction, the scaled objective
pair remains independent of $\gamma$.
\end{corollary}

\begin{proof}
For either unit-penalty construction and any fixed $\beta>0$, set
$\widetilde\theta_j=\beta\theta_j$ for $j=1,2$ and initialize with
$(\widetilde x^0,\widetilde y^0,\widetilde z^0)=(x^0,y^0,\beta z^0)$.
If $\widetilde y^k=y^k$ and $\widetilde z^k=\beta z^k$, each scaled primal
objective is $\beta$ times its unit-penalty counterpart, so the unique
minimizers agree. The multiplier update gives
\[
 \widetilde z^{k+1}=\beta z^k-\gamma\beta(x^{k+1}+y^{k+1})=\beta z^{k+1}.
\]
Induction proves the claim. For each fixed $\beta$, scaling preserves the
independence of the objectives from $\gamma$.
\end{proof}

\subsection{Relation to known threshold bounds}\label{sec:universal}
For the class \eqref{eq:2.4} with finite-valued convex objectives and a KKT
point, let $\gamma_{\mathrm{univ}}$ be the supremum of all $\bar\gamma>0$ such
that, for every dimension $d$, every problem in the class, every
initialization, and every $0<\gamma<\bar\gamma$, the primal-dual sequence
with $\beta=1$ converges to a KKT point. Classical convergence theory
\cite{FortinGlowinski1983} and Theorem~\ref{twelve:thm:main} alone give
\[
 \frac{1+\sqrt5}{2}\le\gamma_{\mathrm{univ}}\le\frac{19}{10}.
\]
Sharper bounds follow from \cite[Corollary~2.3 and Appendix~C]{LiuDaiWen2026}:
\[
 1.886882470025<\gamma_{\mathrm{univ}}<1.886882643762680.
\]
The lower bound applies directly to the identity-coupled class. To see that
their upper bound also applies to finite-valued objectives, consider a finite
projection cycle with vertices $u_i$ and required normals $a_i\in N_C(u_i)$,
where $0,u_i\in C$. The function
\[
 F(u)=\max\{0,\ip{a_i}{u-u_i}:i\in[N]\}
\]
is finite-valued and polyhedral. The normal inequalities imply
$F(u_j)=F(0)=0$, $a_j\in\partial F(u_j)$, and $0\in\partial F(0)$.
Applying this construction to both blocks preserves their optimality
conditions, unique quadratic-regularized updates, and KKT point at the
origin. Negating the second consensus variable and reversing the multiplier
sign gives the convention in \eqref{eq:2.4}. Thus the projection cycle in
\cite[Appendix~C.3]{LiuDaiWen2026} also gives the stated upper bound for this
class. The examples here provide shorter explicit certificates at larger
parameters and do not sharpen those threshold results.

\section{Conclusion}\label{sec:conclusion}

We have given a six-cycle in $\R^{12}$ at $\gamma=39/20$ and a
twelve-cycle in $\R^{24}$ for every $\gamma\in[19/10,2)$, using one fixed
pair of finite-valued polyhedral objectives in the latter case. Both
problems have KKT points and unique primal updates. The iterates remain
bounded, and the norms of the periodic feasibility residuals are bounded
away from zero. These examples give a negative answer to Glowinski's
question of whether multiplier-relaxed ADMM is guaranteed to converge
for general convex problems throughout the interval $(0,2)$. Our
constructions were developed independently of those in
\cite{LiuDaiWen2026} and illustrate how convex interpolation can produce
short ADMM cycles. All certificates are verified using exact arithmetic.
\appendix
\setcounter{table}{0}
\setcounter{figure}{0}
\renewcommand{\thetable}{\arabic{table}}
\renewcommand{\thefigure}{\arabic{figure}}

\section{Positive definiteness of the Gram matrix}\label{app:positive}
The block-circulant structure reduces the $12\times12$ matrix to
six $2\times2$ Hermitian blocks. We give the full diagonalization
and determinant calculation.
First, we prove the $2\times2$ Hermitian Sylvester criterion.
\Needspace{8\baselineskip}
\begin{lemma}\label{HSC}
Consider a Hermitian matrix
\[
H=\begin{pmatrix}\alpha&\beta\\\overline\beta&\gamma\end{pmatrix},
\qquad \alpha,\gamma\in\R,\quad\beta\in\C.
\]
Then
\begin{equation*}
H\succ0 \quad \Longleftrightarrow \quad
\alpha>0\ \text{and}\ \det H>0.
\end{equation*}
\end{lemma}
\begin{proof}
If $\alpha>0$, completing the square gives
\begin{align}
\begin{pmatrix}s\\t\end{pmatrix}^*
H\begin{pmatrix}s\\t\end{pmatrix}
&=\alpha|s|^2+2\operatorname{Re}(\overline s\,\beta t)
+\gamma|t|^2\notag\\
&=\alpha\left|s+\frac{\beta}{\alpha}t\right|^2
+\frac{\alpha\gamma-|\beta|^2}{\alpha}|t|^2\notag\\
&=\alpha\left|s+\frac{\beta}{\alpha}t\right|^2
+\frac{\det H}{\alpha}|t|^2.
\tag{A1}\label{eq:square}
\end{align}
Consequently, if $\alpha>0$ and $\det H>0$, the quadratic form is
strictly positive whenever $(s,t)\ne(0,0)$.
Conversely, if $H\succ0$, evaluating at $(s,t)=(1,0)$ gives
$\alpha>0$. Taking $(s,t)=(-\beta/\alpha,1)$ in
\eqref{eq:square} then gives $\det H>0$.
\end{proof}
\begin{proof}[Proof of Lemma~4.1]
Let $\omega=e^{-\pi\mathrm{i}/3}$ and let $F$ be the unitary six-point discrete
Fourier matrix with entries $F_{jk}=6^{-1/2}\omega^{jk}$ for $j,k=0,\ldots,5$.
With our right-shift convention, the eigenvalue of
$\operatorname{circ}(c_0,\ldots,c_5)$ at frequency $k$ is
\begin{equation*}
  \widehat c_k=\sum_{j=0}^5 c_j\omega^{kj},\qquad k=0,\ldots,5.
\end{equation*}
Writing
\[
F^*AF=D_A,\qquad F^*BF=D_B,\qquad F^*CF=D_C,
\]
we obtain
\begin{equation*}
\begin{pmatrix}F^*&0\\0&F^*\end{pmatrix}
M\begin{pmatrix}F&0\\0&F\end{pmatrix}
=\begin{pmatrix}D_A&D_B\\D_B^*&D_C\end{pmatrix}.
\end{equation*}

Setting $u=F^*x$ and $v=F^*y$, the corresponding quadratic form can be written as
\begin{align*}
\begin{pmatrix}x\\y\end{pmatrix}^*
M\begin{pmatrix}x\\y\end{pmatrix}
&=u^*D_Au+u^*D_Bv+v^*D_B^*u+v^*D_Cv\\
&=\sum_{k=0}^5\left[
\widehat a_k|u_k|^2
+2\operatorname{Re}(\overline{u_k}\widehat b_kv_k)
+\widehat c_k|v_k|^2\right]\\
&=\sum_{k=0}^5
\begin{pmatrix}u_k\\v_k\end{pmatrix}^*
H_k\begin{pmatrix}u_k\\v_k\end{pmatrix},
\end{align*}
where
\[
  H_k=\begin{pmatrix}
       \widehat a_k & \widehat b_k\\
       \overline{\widehat b_k} & \widehat c_k
      \end{pmatrix},\qquad k=0,\ldots,5.
\]
Since $A$ and $C$ are real symmetric, their eigenvalues are real,
and each $H_k$ is Hermitian.
Up to complex conjugation, the four distinct blocks are
\[
H_0=\begin{pmatrix}1&-1\\-1&2\end{pmatrix},\qquad
H_1=\begin{pmatrix}
27&88-104\sqrt3\,\mathrm{i}\\
88+104\sqrt3\,\mathrm{i}&1571
\end{pmatrix},
\]
\[
H_2=\begin{pmatrix}
49&242+82\sqrt3\,\mathrm{i}\\
242-82\sqrt3\,\mathrm{i}&1649
\end{pmatrix},\qquad
H_3=\begin{pmatrix}147&685\\685&3260\end{pmatrix}.
\]
We next show that $H_5=\overline{H_1}$ and $H_4=\overline{H_2}$.
For real coefficients $c_j$, the Fourier eigenvalues satisfy
\[
\widehat c_{6-k}
=\sum_{j=0}^5c_j\omega^{-kj}
=\overline{\widehat c_k},
\qquad k=1,\ldots,5.
\]
Thus the indices occur in conjugate pairs $1\leftrightarrow5$ and
$2\leftrightarrow4$, while indices $0$ and $3$ give real coefficients.
In particular,
\[
H_5=\overline{H_1},\qquad H_4=\overline{H_2}.
\]
Their leading diagonal entries are positive, and direct exact arithmetic gives
\begin{align*}
 \det H_0&=1,\\
 \det H_1&=27\cdot1571-\bigl(88^2+3\cdot104^2\bigr)=2225,\\
 \det H_2&=49\cdot1649-\bigl(242^2+3\cdot82^2\bigr)=2065,\\
 \det H_3&=147\cdot3260-685^2=9995.
\end{align*}
Thus every Fourier block is positive definite by Lemma~\ref{HSC},
and therefore $M\succ0$.
\end{proof}
\section{Exact rational interpolation calculations}\label{app:exact}
Although the cycle vectors involve $R=M^{1/2}$, their inner products
depend only on the integer entries of $M$.
\begin{proof}[Proof of Proposition~4.2]

All sample indices below are interpreted modulo $6$, with values in
$\{1,\ldots,6\}$.
For a pair $(i,j)$, define its \emph{cyclic displacement} to be the
unique $d\in\{0,1,\ldots,5\}$ satisfying
\[
 j-i\equiv d\pmod 6.
\]

Using $P^\top P=I$ and (4.8), we obtain
\begin{align*}
 \ip{p_i}{x_i-x_j}
 &=\ip{P^{i-1}p_1}{P^{i-1}x_1-P^{j-1}x_1}\\
 &=\ip{p_1}{x_1-P^{j-i}x_1}\\
 &=\ip{p_1}{x_1-x_{1+d}}.
\end{align*}
The same argument gives
\begin{equation*}
 \ip{q_i}{y_i-y_j}=\ip{q_1}{y_1-y_{1+d}}.
\end{equation*}
The pairwise inner products depend only on $d$, so it
suffices to evaluate them at $i=1$.
Thus every certificate entry is a rational number.
Exact rational arithmetic gives the values in Table~\ref{tab:values}.
Therefore, the first two families of inequalities in (3.5) hold.

For illustration, two of the $q$-certificates follow immediately from the first
two rows of the lower-left block $B^\top$ of $M$. Since
$\kappa_1=(19e_7+20e_8)/39$,
\[
 \ip{q_1}{y_1}=\kappa_1^\top Me_1
 =\frac{19\cdot224+20(-129)}{39}
 =\frac{1676}{39},
\]
and
\begin{align*}
 \ip{q_1}{y_1-y_2}=\kappa_1^\top M(e_1-e_2)
 &=\frac{19(224-(-151))+20((-129)-224)}{39}\\
 &=\frac{65}{39}=\frac53.
\end{align*}
All remaining entries are obtained in the same way.

\begin{table}[htbp]
\centering
\caption{Exact pairwise interpolation values.}\label{tab:values}\label{tab:1}
\begin{tabular}{c@{\qquad}c@{\qquad}c}
\toprule
Cyclic displacement $d$
& $\ip{p_1}{x_1-x_{1+d}}$
& $\ip{q_1}{y_1-y_{1+d}}$\\
\midrule
1 & $667/1521$     & $5/3$\\
2 & $3953/1521$    & $5342/39$\\
3 & $84382/507$    & $3553/39$\\
4 & $3290/1521$    & $16/13$\\
5 & $1339771/1521$ & $1087/39$\\
\bottomrule
\end{tabular}
\end{table}

Finally,
\begin{equation}\tag{B1}\label{eq:originvalues}
  \ip{p_1}{x_1}=\frac{267058}{1521},\qquad
  \ip{q_1}{y_1}=\frac{1676}{39}.
\end{equation}
By cyclic invariance, the positive values in \eqref{eq:originvalues} prove the remaining inequalities in (3.5).
\end{proof}

\section{Positive definiteness for the interval construction}
\label{app:twelve-positive}
The twelve-cycle Gram matrix uses twelve-point Fourier blocks.
The radical expressions below are exact and certify every block.
\begin{proof}[Proof of Lemma~5.1]
For $k=0,\ldots,11$, let
\[
 \widehat a_k=\sum_{j=0}^{11}a_j e^{-2\pi\mathrm{i}kj/12},
 \qquad
 \widehat b_k=\sum_{j=0}^{11}b_j e^{-2\pi\mathrm{i}kj/12},
 \qquad
 \widehat c_k=\sum_{j=0}^{11}c_j e^{-2\pi\mathrm{i}kj/12}.
\]
Fourier diagonalization of the circulant blocks makes $M$ unitarily
equivalent to the direct sum of the Hermitian matrices
\[
 H_k=\begin{pmatrix}
 \widehat a_k&\widehat b_k\\
 \overline{\widehat b_k}&\widehat c_k
 \end{pmatrix}.
\]
Since the rows in (5.1) are real,
$H_{12-k}=\overline{H_k}$ for $1\leq k\leq11$.
The blocks with indices $0,2,3,4,6$ are
\begin{gather*}
 H_0=H_4=I_2,\qquad
 H_2=\begin{pmatrix}3&-6\\-6&39\end{pmatrix},\qquad
 H_3=\begin{pmatrix}3&1-\mathrm{i}\\1+\mathrm{i}&1\end{pmatrix},\\
 H_6=\begin{pmatrix}753&4086\\4086&22245\end{pmatrix}.
\end{gather*}
Their determinants are, respectively, $1,81,1,1,55089$, and their leading
diagonal entries are positive. The remaining two blocks needed are
\[
 H_\varepsilon^{\mathrm{aux}}
 =\begin{pmatrix}
 342-69\varepsilon\sqrt3
 &1573-140\varepsilon\sqrt3-\mathrm{i}(413+204\varepsilon\sqrt3)\\
 1573-140\varepsilon\sqrt3+\mathrm{i}(413+204\varepsilon\sqrt3)
 &8884+997\varepsilon\sqrt3
 \end{pmatrix},
\]
where $H_1=H_{+1}^{\mathrm{aux}}$ and $H_5=H_{-1}^{\mathrm{aux}}$.
Direct exact arithmetic gives
\[
 \det H_\varepsilon^{\mathrm{aux}}=3403-86\varepsilon\sqrt3>0,
 \qquad 342-69\varepsilon\sqrt3>0
 \quad(\varepsilon=\pm1).
\]
Thus every block is positive definite by the $2\times2$ Hermitian
Sylvester criterion. It follows that $M\succ0$.
\end{proof}

\section{Rational certificates for the interval construction}
\label{app:twelve-exact}
The following coordinate calculation verifies the four families
of interpolation inequalities needed for the two endpoint slopes.
\begin{proof}[Proof of Proposition~5.2]
Every inner product can be computed from $M$ without evaluating its square
root, because
\[
 \ip{Ru}{Rv}=u^\top Mv.
\]

Let $S$ be the cyclic shift on $\R^{12}$ defined by $Se_i=e_{i+1}$, and
set $P=\operatorname{diag}(S,S)$. The circulant structure gives
$P^\top MP=M$, while all coordinate vectors in (5.5) are
simultaneous shifts of their $i=1$ counterparts.
The pairwise inner products depend only on the displacement
$d\equiv j-i\pmod{12}$, and the origin inner products are independent
of $i$.

For $d\in\{1,\ldots,11\}$, define
\begin{equation}\tag{D1}\label{twelve:eq:table-defs}
 \begin{aligned}
 U_d&:=361\ip{p_1}{x_1-x_{1+d}},&
 V_d&:=19\ip{z_1}{x_1-x_{1+d}},\\
 W_d&:=19\ip{q_1}{y_1-y_{1+d}},&
 T_d&:=\ip{z_1}{y_1-y_{1+d}}.
 \end{aligned}
\end{equation}

The coordinate formulas give the origin values in
\eqref{twelve:eq:origin-values} and the certificate entries defined in
\eqref{twelve:eq:table-defs}, listed in Table~\ref{twelve:tab:cert}.

\begin{table}[htbp]
\centering
\caption{Exact integer certificates for the eleven nonzero cyclic displacements.}
\label{twelve:tab:cert}\label{tab:2}
\begin{tabular}{rrrrr}
\toprule
$d$&$U_d$&$V_d$&$W_d$&$T_d$\\
\midrule
1&363725&83034&36&1344\\
2&474&2933&4647&363\\
3&145&58561&3639&1341\\
4&4292&17697&9333&887\\
5&3184&51344&7646&1204\\
6&2553&29329&9421&1049\\
7&368725&68676&8024&1066\\
8&891&26463&4747&683\\
9&734837&93396&4364&1066\\
10&322&11889&31&159\\
11&732344&100566&384&1206\\
\bottomrule
\end{tabular}
\end{table}

For example, the first column of the lower-left block $B^\top$ gives
\[
 \ip{q_1}{y_1}
 =\frac{9\cdot864+10(-342)}{19}=\frac{4356}{19}.
\]
For displacement $d=1$,
\[
 \ip{q_1}{y_1-y_2}
 =\frac{9(864-(-480))+10((-342)-864)}{19}
 =\frac{36}{19}.
\]
The origin values are
\begin{equation}\tag{D2}\label{twelve:eq:origin-values}
 \begin{aligned}
 \ip{p_1}{x_1}&=\frac{184291}{361},&
 \ip{z_1}{x_1}&=\frac{45324}{19},\\
 \ip{q_1}{y_1}&=\frac{4356}{19},&
 \ip{z_1}{y_1}&=864.
 \end{aligned}
\end{equation}
The positivity of the entries in Table~\ref{twelve:tab:cert}
and \eqref{twelve:eq:origin-values}, together with cyclic invariance,
proves (5.6) and (5.7) for all
indices.
\end{proof}

\section{Semidefinite search for a Gram matrix}\label{app:search}
The matrices in Sections~4 and~5 can be sought through a finite semidefinite
program. Fix $N\in\{6,12\}$, let $v_i=e_i$ and $w_i=e_{N+i}$ in
$\R^{2N}$, and interpret indices cyclically within each block.
For a base parameter $\bar\gamma>0$, define coefficient vectors
\[
 \xi_i=\bar\gamma^{-1}(w_i-w_{i+1})-v_i,\qquad
 \kappa_i=w_i-\xi_i-v_i,\qquad
 \pi_i=\kappa_i+v_i-v_{i-1}.
\]
Given a positive-definite Gram matrix $M$ and $R=M^{1/2}$, the choices
$y_i=Rv_i$, $z_i=Rw_i$, $x_i=R\xi_i$, $q_i=R\kappa_i$, and $p_i=R\pi_i$
satisfy the reverse ADMM relations \eqref{eq:3.4} at $\gamma=\bar\gamma$.
Moreover, $\ip{Ra}{Rb}=a^\top Mb$, so every interpolation test is
linear in the entries of $M$.

Let $\mathcal C_N$ be the linear space of symmetric block-circulant
matrices
\[
 M=\begin{pmatrix}A&B\\B^\top&C\end{pmatrix},
\]
where $A$ and $C$ are symmetric circulants and $B$ is circulant.
For $N=6$ and $\bar\gamma=39/20$, one may maximize a common margin:
\begin{align*}
 \max_{M,t}\quad &t\\
 \text{subject to}\quad
 &M\in\mathcal C_N,\quad \operatorname{tr}M=1,\quad M\succeq tI_{2N},\\
 &\pi_i^\top M(\xi_i-\xi_j)\ge t &&(i\ne j),\\
 &\kappa_i^\top M(v_i-v_j)\ge t &&(i\ne j),\\
 &\pi_i^\top M\xi_i\ge t,\quad \kappa_i^\top Mv_i\ge t &&(i\in[N]).
\end{align*}
The trace condition removes the trivial scaling freedom.
If a feasible pair $(M,t)$ has $t>0$, then $M$ is positive
definite and the cycle vectors satisfy the strict inequalities in
\eqref{eq:3.5}.

For $N=12$ and $\bar\gamma=19/10$, add the linear constraints
\begin{align*}
 &w_i^\top M(\xi_i-\xi_j)\ge t,\quad
   w_i^\top M(v_i-v_j)\ge t &&(i\ne j),\\
 &w_i^\top M\xi_i\ge t,\quad w_i^\top Mv_i\ge t &&(i\in[N]).
\end{align*}
These constraints certify the inequalities for the increments
$z_i/19$ used to form the upper endpoint slopes in the fixed-objective
construction. The use of interpolation
and Gram lifting is related to \cite{GoujaudDieuleveutTaylor2023};
the affine constraints here encode multiplier-relaxed two-block ADMM.

\section{The state cycle and multiplier correlations}\label{app:correlations}

The normalized dual correlations follow from the block $C$. Indexing the
following tuple from zero, we obtain
\begin{equation}\tag{F1}\label{eq:dual-corr}
 \frac{\ip{z_{1+k}}{z_1}}{\norm{z_1}^2}
 =
 \bigl(
 1,-\frac{556}{1617},\frac{7}{1617},-\frac{517}{1617},
 \frac{7}{1617},-\frac{556}{1617}
 \bigr)_{k\bmod6},\qquad k\ge0,
\end{equation}

\begin{figure}[htb!]
\centering{\vspace{0cm}\begin{tabular}{ccc}
	\vspace{-0cm}
		\includegraphics[scale=0.65]{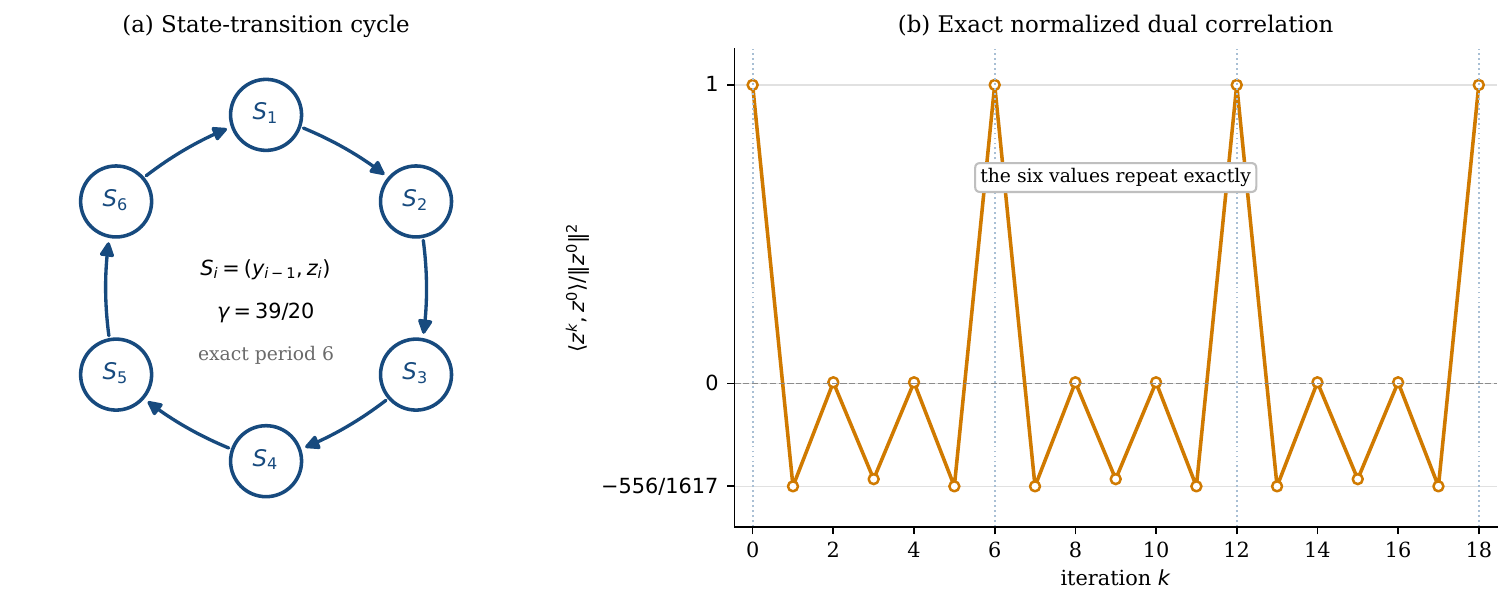}
	\end{tabular}} \vspace{0cm}\caption{The certified six-cycle
}
	\label{fig:cycle}\end{figure}

Figure~\ref{fig:cycle} illustrates the state transitions and these correlations.
The left panel shows the transition
$S_i=(y_{i-1},z_i)\mapsto S_{i+1}$, with indices modulo six. The right plot shows the exact
correlation in \eqref{eq:dual-corr}, repeated every six iterations.
The plotting coordinates are rounded; the certificate values are exact.

\FloatBarrier

\section*{Statements and Declarations}

\subsection*{Funding}
The research of Min Tao was supported by the National Natural Science Foundation
of China (Grant No.\ 12471289).

\subsection*{Competing interests}
The author declares no conflict of interest.

\subsection*{Data availability}
The Gram matrices and exact certificate values are provided in the article and its
appendices.

\subsection*{AI use and author verification}
The author used OpenAI
to assist with literature searches, check the manuscript for errors,
polish the English, and also
used OpenAI to draw Figure~\ref{fig:cycle}. The author
 have verified its contents and  take responsibility
for the final version.

\end{document}